\documentclass[11pt,a4paper]{article}

\usepackage{amsmath,amssymb,amsthm,mathtools}
\usepackage[hmargin=24mm,vmargin=23mm]{geometry}
\usepackage{microtype}
\usepackage{tikz}
\usetikzlibrary{arrows.meta}
\usepackage[hidelinks]{hyperref}

\definecolor{frontblue}{HTML}{14638C}
\definecolor{frontred}{HTML}{A54226}
\definecolor{gridgray}{HTML}{A1ABB4}
\definecolor{gridshade}{HTML}{EAF3F7}
\tikzset{cellgrid/.style={gridgray,line width=.43pt},
         coarsegrid/.style={black!75,line width=.85pt},
         figlabel/.style={font=\small},
         figarrow/.style={-{Stealth[length=2mm]},black!65,line width=.6pt}}

\newtheorem{theorem}{Theorem}[section]
\newtheorem{lemma}[theorem]{Lemma}
\numberwithin{equation}{section}

\newcommand{\D}{D_{\Box}}
\newcommand{\E}{\mathbb E}
\newcommand{\OPT}{\mathrm{OPT}}
\newcommand{\eps}{\varepsilon}
\newcommand{\calR}{\mathcal{R}}

\title{Subpolynomial Coloring of Rectangle Delaunay Graphs}
\author{Chaya Keller\thanks{Institute for the Theory of Computing,
Faculty of Computer and Information Science,
Ben-Gurion University of the Negev,
Be'er Sheva 84105, Israel and
School of Computer Science, Ariel University, Israel. \texttt{chayak@bgu.ac.il}
}}
\date{}
\hypersetup{pdftitle={Subpolynomial coloring of planar rectangle Delaunay graphs},
            pdfauthor={Chaya Keller}}

\begin{document}
\maketitle

\begin{abstract}
The rectangle Delaunay graph of a planar point set joins two points if some axis-parallel rectangle contains exactly those two points. We show that its chromatic number is at most $\exp(O(\log n/\log\log n))$ for every $n$-point set. This subpolynomial bound improves the best known $O(n^{0.368})$ upper bound obtained by Chan (2012) and narrows the gap to the best known lower bound of $\exp(\Omega(\sqrt{\log n}))$, obtained recently by Tomon. 
Our result also shows that the independence number of the Delaunay graph of any planar set of $n$ points is $\Omega(n^{1-o(1)})$, proving a conjecture of Chen, Pach, Szegedy and Tardos (2009).
\end{abstract}

\section{Introduction}

\subsection{Background}

Let $P$ be a finite set of points in the plane. The \emph{rectangle Delaunay graph} $\D(P)$ has vertex set $P$. Two points $p,q$ form an edge if some closed axis-parallel rectangle meets $P$ in exactly $\{p,q\}$. Equivalently, their closed bounding rectangle contains no third point of $P$. For a graph $G$, let $\chi(G)$ denote its chromatic number, i.e., the minimum number of colors needed to color the vertices of $G$ so that
adjacent vertices receive different colors. Let $\alpha(G)$ denote the \emph{independence number} of $G$, i.e., the maximum size of an \emph{independent set} (that is, a set of vertices that contains no edges) in $G$. Write
\[
  X(n)=\max_{|P|\le n}\chi(\D(P)), \qquad \alpha(n)=\min_{|P| = n} \alpha(\D(P)).
\]
Note that for any graph $G$ on $n$ vertices, we have $\alpha(G) \geq n/\chi(G)$, as any color class is an independent set.

Motivated by a frequency assignment problem in cellular telephone networks, Even, Lotker, Ron and Smorodinsky~\cite{EvenEtAl} asked in 2003, whether for every set $P$ of $n$ points in the plane, $\D(P)$ contains an independent set of size $\Omega(n)$. In other words, is it true that $\alpha(n)=\Omega(n)$? In 2009, Chen, Pach, Szegedy, and Tardos~\cite{ChenPachSzegedyTardos} answered the question on the negative, showing that for a random planar point set $P$, we have  $\alpha(\D(P))=O(n(\log\log n)^2/\log n)$ with a high probability. On the other hand, they conjectured that $\alpha(n)=\Omega(n^{1-o(1)})$. The question of estimating $\alpha(n)$ and the related question of estimating the maximum chromatic number $X(n)$ have become well-known and were studied in numerous works (e.g.,~\cite{Ajwani,Chan,HarPeledSmorodinsky,KrizNesetril,Tomon}). Yet, the gap between the best known upper bound and the best known lower bound remains very large.

The history of the upper bounds on $X(n)$ can be pictured as a building whose floors are built on one another. Har-Peled and Smorodinsky~\cite{HarPeledSmorodinsky} laid the foundation with an $O(\sqrt n)$ bound using monotone chains. Ajwani, Elbassioni, Govindarajan and Ray~\cite{Ajwani} obtained the bound $O(n^{2-\varphi+\eps})$ for every fixed $\eps>0$, where $\varphi=(1+\sqrt5)/2$. Chan~\cite{Chan} improved the bound to $O(n^{0.368})$, the best previous general upper bound.\footnote{Some of the earlier results were stated in terms of
conflict-free (CF) coloring, which we define below. The worst-case
CF chromatic number on $n$ points differs from the worst-case chromatic
number of the rectangle Delaunay graph by at most a logarithmic factor
(see Section~\ref{sec:applications}). We therefore take the ordinary
chromatic number as our main parameter and state the previous bounds
in these terms as well.}

The lower bounds on $X(n)$ were developed along a different line. A construction of K\v{r}\'{i}\v{z} and Ne\v{s}et\v{r}il~\cite{KrizNesetril} implies that the chromatic number grows to infinity with $n$, since a two-dimensional Hasse diagram is a subgraph of a rectangle Delaunay graph. 
Chen, Pach, Szegedy, and Tardos~\cite{ChenPachSzegedyTardos} showed that random planar point sets can require $\Omega(\log n/(\log\log n)^2)$ colors. Jin, Kwan, and Lichev~\cite{JinKwanLichev} showed that $\Theta(\log n/\log\log n)$ colors are typically necessary and sufficient in that random model. Dam\'asdi~\cite{Damasdi} constructed rectangle Delaunay graphs with subgraphs of arbitrarily large chromatic number and girth. Tomon~\cite{Tomon} raised the general lower bound to $X(n) \geq \exp(\Omega(\sqrt{\log n}))$, using a hierarchical construction of permutations.
Hence, the best previously known bounds are 
$\exp(\Omega(\sqrt{\log n})) \leq X(n) \leq O(n^{0.368})$.

\subsection{Our results}

Our main result is the following theorem.

\begin{theorem}\label{thm:color}
For every $n$-point set $P$ in the plane,
\[
    \chi(\D(P))\le \exp\!\left(O\!\left(\frac{\log n}{\log\log n}\right)\right).
\]
Consequently,
\[
   \alpha(n) \geq n\exp\!\left(-O\!\left(\frac{\log n}{\log\log n}\right)\right).
\]
\end{theorem}

Theorem~\ref{thm:color} proves the aforementioned conjecture of Chen, Pach, Szegedy and Tardos~\cite{ChenPachSzegedyTardos} which asserts that $\alpha(n)=\Omega(n^{1-o(1)})$ and answers a question of
Jin, Kwan, and Lichev~\cite[Section 1]{JinKwanLichev}, who asked whether
$X(n)=O(n^{o(1)})$. 

In Appendix~\ref{sec:refinement} we present a slightly sharper upper bound: For some absolute constant $c>0$ and all sufficiently large $n$,
\begin{equation}
    \log X(n)\le
  \frac{4\log 2\,\log n}
       {\log\log n+c(\log\log\log n)^2}.
\end{equation}
We present the more direct proof of Theorem~\ref{thm:color} in the body of the paper since it is relatively simple and elegant. The refinement in the appendix requires a more detailed analysis.

The proof of Theorem~\ref{thm:color} builds upon the previous upper bound proofs, and especially upon the work of Chan~\cite{Chan}, along with several additional algorithmic ingredients. Unlike the work~\cite{Chan}, our proof does not require 
computer-assisted analysis. 

%While the previous best bound was obtained %through a computer-assisted
%analysis of his recurrence~\cite[Section~2.4]{Chan}, we give a
%self-contained proof of Theorem~\ref{thm:color} and analyze the
%recursion using elementary estimates.

%\medskip

%\subparagraph*{
\medskip \noindent \textbf{Applications.} Theorem~\ref{thm:color} yields two consequences in a similar way to the consequences that
Chan~\cite[Sections~1.1 and~1.3]{Chan} derived from his earlier bounds.

A coloring of $P$ is \emph{conflict-free} with respect to rectangles if every rectangle that meets $P$ contains a color appearing exactly once in its intersection with $P$. In the \emph{discrete independent set problem} for points and rectangles, the input consists of points with nonnegative weights and a family $\calR$ of rectangles. The goal is to find a maximum-weight subset meeting each rectangle of $\calR$ in at most one point.

\begin{theorem}\label{thm:applications}
For $n$ planar points and axis-parallel rectangles, the following bounds hold.
\begin{enumerate}
  \item A proper rectangle Delaunay coloring and a conflict-free coloring can each be found deterministically in polynomial time using $\exp(O(\log n/\log\log n))$ colors.
  \item For weighted discrete independent set there is a randomized, expected polynomial-time algorithm with approximation factor $\exp(O(\log n/\log\log n))$. In the unweighted case the factor is $\exp(O(\log \OPT/\log\log \OPT))$, where $\OPT$ is the optimal cardinality.
\end{enumerate}
\end{theorem}

\subsection{Organization of the paper}

In Section~\ref{sec:overview} we present a detailed overview of the proof.
In Section~\ref{sec:proof} we define the grid problem, give the decomposition and the survival argument, and prove Theorems~\ref{thm:independent} and~\ref{thm:color}. In Section~\ref{sec:applications} we prove the algorithmic consequences in Theorem~\ref{thm:applications}.
In Appendix~\ref{sec:refinement} we sharpen the upper bound by tuning the projected grid sizes. 

\section{Overview of the Proof}\label{sec:overview}

The proof is more naturally phrased in terms of independent sets. As was written above, a largest color class in a $k$-coloring is an independent set, and has size at least $n/k$. Conversely, if every $m$-point set for $m\le n$ contains an independent set of size at least $m/k$, we can remove such sets successively to obtain a partition of $\D(P)$ into $O(k\log(2n))$ independent sets and color each independent set with a different color. The extra logarithmic factor is absorbed by our bound. 
We therefore concentrate on the formulation of Theorem~\ref{thm:color} in terms of independent
sets which we restate here for the sake of convenience. In what follows, we present both our result and the earlier
bounds in terms of how large an independent set one can always find
in a rectangle Delaunay graph.

\begin{theorem}[Theorem~\ref{thm:color} restated]\label{thm:independent}
For every set $P$ of $n$ points in the plane, the rectangle Delaunay graph $\D(P)$ contains an independent set of size at least
\[
   n\exp\!\left(-O\!\left(\frac{\log n}{\log\log n}\right)\right).
\]
\end{theorem}

The earlier lower bounds on the size of a guaranteed independent set
build on one another. Stage~A gives an independent set of size
$\Omega(\sqrt n)$, which serves as the base case for the grid recursion
in Stage~B. That recursion raises the guarantee to
$n^{\varphi-1-o(1)}$, where $\varphi-1=0.618\ldots$. Stage~C1 uses the
Stage~B bound to obtain $n^{0.622-o(1)}$. Stage~C2 improves Stage C1 and gives a guarantee of
$\Omega(n^{0.632})$. Stage~D is our contribution and gives the
$n^{1-o(1)}$ guarantee in Theorem~\ref{thm:independent}. Its proof uses
the grid decompositions developed in the earlier stages, so we sketch
those stages before describing the new argument.

\subsection{The previous results}

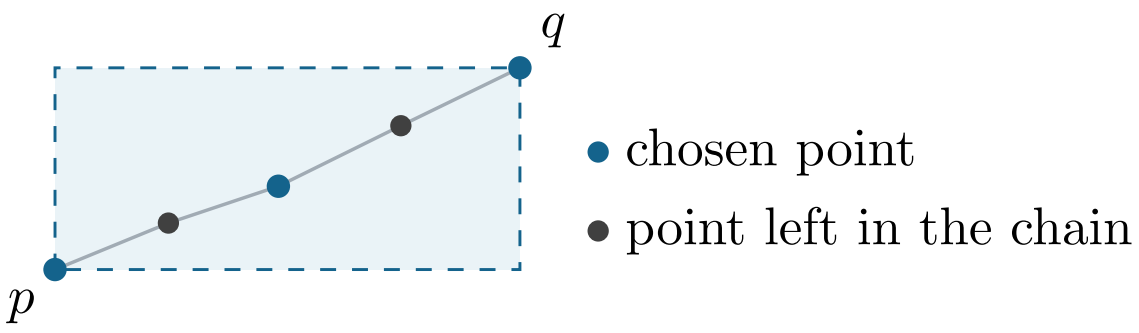
\begin{figure}[htbp]
\centering
\begin{tikzpicture}[x=.75cm,y=.58cm]
  \fill[gridshade] (.75,.50) rectangle (4.85,2.80);
  \draw[frontblue,dashed,line width=.55pt] (.75,.50) rectangle (4.85,2.80);
  \draw[gridgray,line width=.65pt] (.75,.50)--(1.75,1.03)--(2.72,1.45)--(3.80,2.14)--(4.85,2.80);
  \foreach \x/\y in {.75/.50,2.72/1.45,4.85/2.80}{\fill[frontblue] (\x,\y) circle (2.2pt);}
  \foreach \x/\y in {1.75/1.03,3.80/2.14}{\draw[fill=white,black!75] (\x,\y) circle (1.8pt);}
  \node[figlabel,below left] at (.75,.50) {$p$};
  \node[figlabel,above right] at (4.85,2.80) {$q$};
  \node[figlabel,anchor=west] at (5.60,1.84) {chosen point};
  \fill[frontblue] (5.54,1.84) circle (2.0pt);
  \node[figlabel,anchor=west] at (5.60,.94) {point left in the chain};
  \draw[fill=white,black!75] (5.54,.94) circle (1.8pt);
\end{tikzpicture}
\caption{Alternating points on a monotone chain. Every pair of chosen points has an intervening point in its bounding rectangle.}
\label{fig:chain}
\end{figure}

\subparagraph*{A. Monotone chains.}
The square-root bound goes back to Har-Peled and
Smorodinsky~\cite{HarPeledSmorodinsky}. Order the points from left to
right. The Erd\H{o}s--Szekeres
theorem~\cite{ErdosSzekeres} gives a chain of at least $\sqrt n$ points
whose $y$-coordinates are nondecreasing or nonincreasing. Select the points in positions $1,3,5,\ldots$ along the chain  (see Figure~\ref{fig:chain}).
The selected points form an independent set of size at least
$\sqrt n/2$.

\begin{figure}[htbp]
\centering
\begin{tikzpicture}[x=1.39cm,y=1.39cm,
  frontier edge/.style={line width=.60pt},
  bounding box edge/.style={frontblue,dash pattern=on 3pt off 2pt,line width=.56pt}]
  \coordinate (p) at (1.24,1.56);
  \coordinate (q) at (3.42,3.43);
  \coordinate (w) at (1.65,1.82);
  \coordinate (shared) at (1.93,1.50);

  \fill[gridshade] (1,1) rectangle (2,2);
  \foreach \index in {0,...,4}
    \draw[cellgrid] (\index,0)--(\index,4) (0,\index)--(4,\index);
  \draw[bounding box edge] (p) rectangle (q);

  \draw[frontblue,frontier edge]
    (1.55,1.92)--(w)--(1.75,1.72)--(1.85,1.63)--(shared);
  \draw[frontred,frontier edge]
    (1.54,1.08)--(1.64,1.18)--(1.74,1.28)--(1.84,1.39)--(shared);
  \foreach \x/\y in {1.55/1.92,1.65/1.82,1.75/1.72,1.85/1.63}
    \fill[frontblue] (\x,\y) circle (1.65pt);
  \foreach \x/\y in {1.54/1.08,1.64/1.18,1.74/1.28,1.84/1.39}
    \fill[frontred] (\x,\y) circle (1.65pt);
  \draw[black!75,fill=white,line width=.55pt] (shared) circle (1.75pt);

  \foreach \point in {p,q}
    \fill[black!78] (\point) circle (1.85pt);
  \fill[black!78] (3.68,3.18) circle (1.65pt);
  \fill[black!78] (3.76,3.73) circle (1.65pt);
  \node[figlabel,below left,inner sep=2pt] at (p) {$p$};
  \node[figlabel,above,inner sep=2pt] at (q) {$q$};
  \node[figlabel,above right,inner sep=1.5pt] at (w) {$w$};

  \draw[frontblue,frontier edge] (4.24,2.47)--(4.59,2.47);
  \node[figlabel,anchor=west] at (4.65,2.47) {Northeast frontier};
  \draw[frontred,frontier edge] (4.24,2.00)--(4.59,2.00);
  \node[figlabel,anchor=west] at (4.65,2.00) {Southeast frontier};
  \draw[bounding box edge] (4.24,1.53)--(4.59,1.53);
  \node[figlabel,anchor=west] at (4.65,1.53) {Bounding rectangle of $p,q$};
\end{tikzpicture}
\caption{A coarse grid with five points on each frontier of the shaded cell.
The hollow point belongs to both frontiers. The point $w$ of the northeast
frontier lies in the bounding rectangle of $p$ and $q$ and blocks $pq$.}
\label{fig:fronts}
\end{figure}
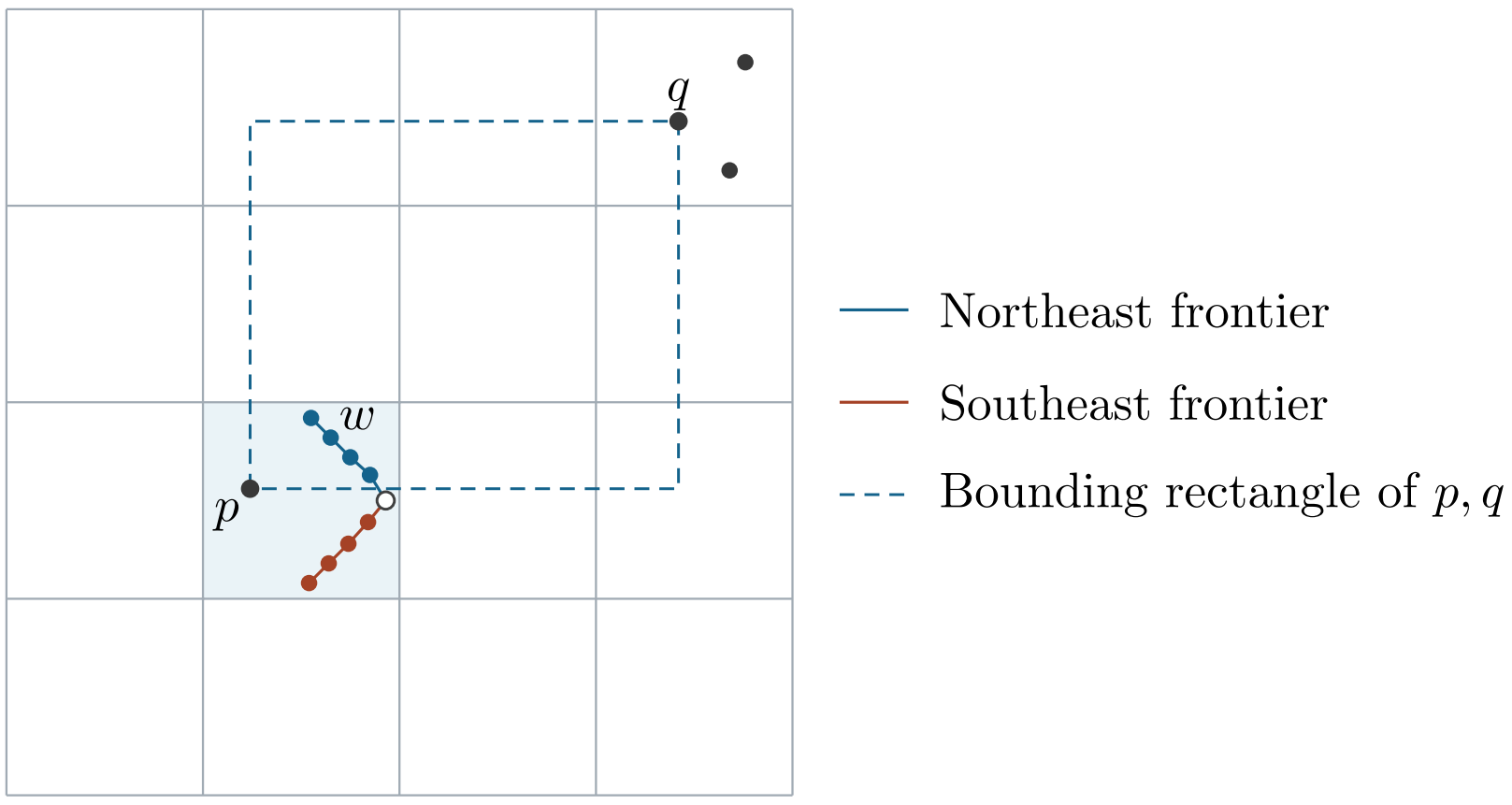

\subparagraph*{B. The grid}
Ajwani, Elbassioni, Govindarajan, and Ray~\cite{Ajwani} used a
recursive grid decomposition to show that every $n$-vertex rectangle
Delaunay graph has an independent set of size at least
$n^{\varphi-1-o(1)}$.
Divide the points into $r$ horizontal strips of about $n/r$ points each, and do the same vertically. This gives an $r\times r$ coarse grid. Inside each cell, mark its \emph{northeast frontier}, the points with no point in the cell strictly to their right and above them. Mark the \emph{southeast frontier} in the same way, with ``below'' in place of ``above.'' The northeast frontier runs downwards as we move to the right, while the southeast frontier runs upwards. As Figure~\ref{fig:fronts} illustrates, an edge of the Delaunay graph both of whose endpoints are not frontiers, cannot join cells in different rows and different columns.

\begin{figure}[htbp]
\centering
\begin{tikzpicture}[x=1.42cm,y=1.42cm,
  within cell/.style={line width=.70pt},
  between cells/.style={line width=.66pt,dash pattern=on 2.5pt off 2pt}]
  \foreach \col in {0,...,3} {
    \pgfmathtruncatemacro{\neRow}{3-\col}
    \fill[gridshade] (\col,\neRow) rectangle ++(1,1);
    \fill[frontred!12] (\col,\col) rectangle ++(1,1);
  }
  \foreach \index in {0,...,4}
    \draw[cellgrid] (\index,0)--(\index,4) (0,\index)--(4,\index);

  % The triples are in left-to-right order within their cells.
  \foreach \col/\xFirst/\yFirst/\xMiddle/\yMiddle/\xLast/\yLast in {
    0/.56/.92/.63/.66/.90/.60,
    1/.55/.89/.78/.83/.89/.56,
    2/.57/.93/.69/.68/.91/.61,
    3/.55/.91/.80/.81/.91/.57
  } {
    \pgfmathtruncatemacro{\neRow}{3-\col}
    \coordinate (ne-\col-first) at ({\col+\xFirst},{\neRow+\yFirst});
    \coordinate (ne-\col-middle) at ({\col+\xMiddle},{\neRow+\yMiddle});
    \coordinate (ne-\col-last) at ({\col+\xLast},{\neRow+\yLast});
  }
  \foreach \col/\xFirst/\yFirst/\xMiddle/\yMiddle/\xLast/\yLast in {
    0/.54/.11/.81/.18/.89/.41,
    1/.56/.08/.62/.35/.90/.44,
    2/.55/.12/.79/.21/.91/.42,
    3/.56/.09/.64/.33/.89/.41
  } {
    \coordinate (se-\col-first) at ({\col+\xFirst},{\col+\yFirst});
    \coordinate (se-\col-middle) at ({\col+\xMiddle},{\col+\yMiddle});
    \coordinate (se-\col-last) at ({\col+\xLast},{\col+\yLast});
  }

  \foreach \col in {0,...,2} {
    \pgfmathtruncatemacro{\nextCol}{\col+1}
    \draw[frontblue!73,between cells]
      (ne-\col-last)--(ne-\nextCol-first);
    \draw[frontred!73,between cells]
      (se-\col-last)--(se-\nextCol-first);
  }

  \foreach \col in {0,...,3} {
    \pgfmathtruncatemacro{\neRow}{3-\col}
    \fill[black!34] ({\col+.19},{\neRow+.34}) circle (1.1pt);
    \fill[black!34] ({\col+.33},{\neRow+.51}) circle (1.1pt);
    \fill[black!34] ({\col+.19},{\col+.66}) circle (1.1pt);
    \fill[black!34] ({\col+.33},{\col+.49}) circle (1.1pt);

    \draw[frontblue,within cell] (ne-\col-first)--(ne-\col-middle)--(ne-\col-last);
    \draw[frontred,within cell] (se-\col-first)--(se-\col-middle)--(se-\col-last);
    \foreach \point in {first,middle,last} {
      \fill[frontblue] (ne-\col-\point) circle (1.6pt);
      \fill[frontred] (se-\col-\point) circle (1.6pt);
    }
  }

  \fill[gridshade] (4.23,2.37) rectangle (4.53,2.67);
  \draw[frontblue,within cell] (4.28,2.61)--(4.48,2.43);
  \fill[frontblue] (4.28,2.61) circle (1.4pt);
  \fill[frontblue] (4.48,2.43) circle (1.4pt);
  \node[figlabel,anchor=west,align=left,inner sep=0pt] at (4.65,2.52)
    {Northeast frontiers\\[-1pt]\scriptsize Descending chain};

  \fill[frontred!12] (4.23,1.33) rectangle (4.53,1.63);
  \draw[frontred,within cell] (4.28,1.39)--(4.48,1.57);
  \fill[frontred] (4.28,1.39) circle (1.4pt);
  \fill[frontred] (4.48,1.57) circle (1.4pt);
  \node[figlabel,anchor=west,align=left,inner sep=0pt] at (4.65,1.48)
    {Southeast frontiers\\[-1pt]\scriptsize Ascending chain};
\end{tikzpicture}
\caption{Frontiers along two diagonals of the coarse grid. Reading the blue
cells from left to right gives a descending chain of northeast frontier
points. The red cells give an ascending chain of southeast frontier points.
The dashed segments join the last point in one cell to the first point in
the next.}
\label{fig:frontier-diagonals}
\end{figure}
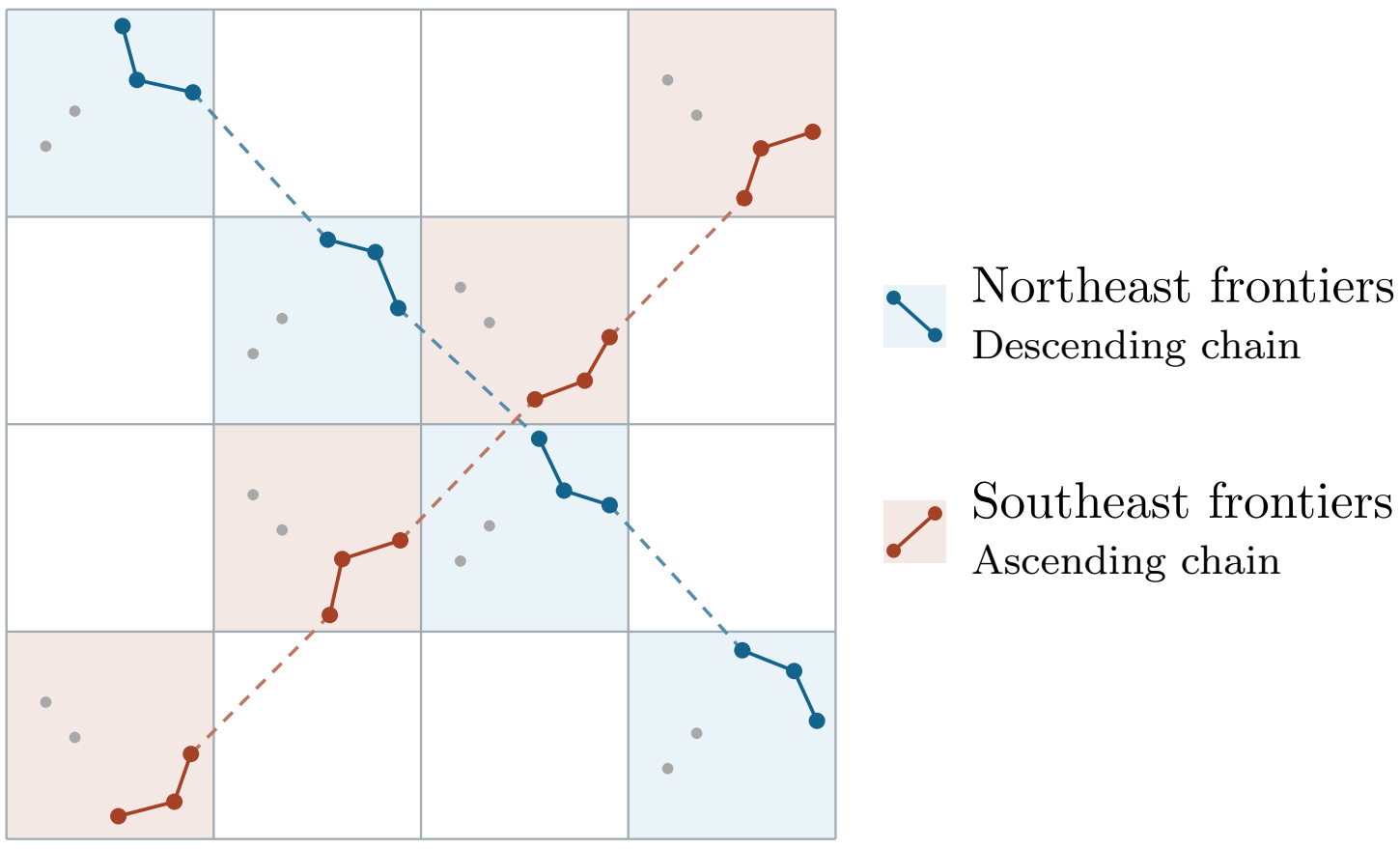

Suppose first that the frontiers contain at least half the points. The frontiers on each appropriate grid diagonal can be concatenated into a monotone chain (see Figure \ref{fig:frontier-diagonals}). There are $O(r)$ such diagonals, so a chain contains $\Omega(n/r)$ points. Taking all odd points in the chain gives the same order of magnitude for the independent set.

Otherwise a constant fraction of the points are off the frontiers. Find an independent set recursively in each coarse column. If $T(m)$ is the guaranteed size on $m$ points, a typical column gives about $T(n/r)$ points. A representative coarse row therefore receives, in average, about $T(n/r)$ points after the column choices. Find an independent set in each coarse row among the points it receives. The union is independent since there are no edges across both coarse indices. The resulting recurrence is
\begin{equation}\label{eq:ajwani}
  T(n)\ge \Omega^*\!\left(\min\{n/r,\ rT(T(n/r))\}\right),
\end{equation}
where the minimum allows for either distribution of points between the frontiers and the rest.
Here and in the recurrences below, $\Omega^*$ suppresses polylogarithmic losses. 

The phrase ``in average'' above is quite informal.
Its formal version partitions each column into independent classes, splits large classes, and randomly permutes the class indices separately in each column. This controls the number of points in every row for each class index up to a polylogarithmic factor.  Beginning with $T(n)=\Omega(\sqrt n)$ and balancing the two terms sends an exponent $\alpha$ to $1/(2-\alpha^2)$. Iterating gives exponents approaching $\varphi-1$.

\subparagraph*{C1. Thin rows.} Chan~\cite[Sections~2.2--2.4]{Chan} uses the bound from Stage~B to
guarantee an independent set of size at least $n^{0.622-o(1)}$ in
Stage~C1, and refines the recursion further in Stage~C2 to improve
the guarantee to $\Omega(n^{0.632})$.
The recursion in \eqref{eq:ajwani} does redundant work by accounting
for Delaunay edges within each coarse cell twice, once in the column
call and once in the row call. Chan observes that the column calls can ignore these edges if the row calls account for them. To express this, suppose the input already has $h$ \emph{thin rows}. The graph for $T(n,h)$ includes only Delaunay edges across different input thin rows. First, a column call treats the $r$ coarse rows as its input rows. A subsequent row call works with the $h/r$ thin rows inside its coarse row. The argument above yields the recurrence \eqref{eq:chan-one}.
Interchanging the roles of the row and column calls yields
\eqref{eq:chan-two}.
\begin{align}
  T(n,h)&\ge \Omega^*\!\left(\min\{n/r,\ rT(T(n/r,r),h/r)\}\right),\label{eq:chan-one}\\
  T(n,h)&\ge \Omega^*\!\left(\min\{n/r,\ rT(T(n/r,h/r),r)\}\right).\label{eq:chan-two}
\end{align}
One thin row is itself independent in this graph, giving $T(n,h)\ge n/h$. The earlier bound from \eqref{eq:ajwani} can also be used at any call. In Chan's first improvement, the two orders allow the inner calls to reduce the number of thin rows quickly enough for the $n/h$ bound to help. A short chain of calls already raises the independent-set exponent to about $0.622$.

\subparagraph*{C2. Thin rows and columns.} 
Chan refines the argument by passing through a sequence of coarser
grids within each call and keeping track of both thin rows and thin
columns in the recursive subproblems. The thin rows and columns of
the call stay fixed throughout this sequence. To picture a coarsening
step, merge each $2\times2$ block of coarse cells into a single cell.
This roughly halves the number of coarse rows and columns. At each
scale, mark the northeast and southeast frontiers of the active
points in each cell. Handle the points outside these frontiers at
the current scale, and carry the frontier points to the next scale.
At the stopping scale, handle the remaining frontier points separately.

Let $T(n,v,h)$ denote the independent-set size guaranteed for $n$
points with $v$ thin columns and $h$ thin rows. In each call, we
consider only Delaunay edges whose endpoints lie in different thin
rows and different thin columns of its input grid. Write $r'$ for
the scale of the current coarse grid, with about $r'$ rows and $r'$
columns. We start at scale $\min\{v,h\}$ and coarsen down to a chosen
stopping scale $r$. With the same conventions on rounding and
polylogarithmic factors as above, Chan's recurrence is
\begin{equation}\label{eq:chan-three}
 T(n,v,h)\ge \Omega^*\!\left(
 \min_{r\le r'\le \min\{v,h\}}
 \left\{\frac nr,\,
 r'T\!\left(T(n/r',v/r',r'),r',h/r'\right)\right\}\right).
\end{equation}

To understand the nested calls, consider the points assigned to a
scale $r'$. First work within each coarse column. The column contains
at most about $n/r'$ points and has about $v/r'$ thin columns. Its
input rows are the $r'$ coarse rows. Thus the column call contributes
the inner term $T(n/r',v/r',r')$ and handles edges within a coarse
column whose endpoints lie in different coarse rows.

Next collect the selected points in each coarse row. The
representative-row calculation from Stage~B gives
$T(n/r',v/r',r')$ as the scale of the number of points entering a row
call, up to the suppressed factors. This call uses the $r'$ coarse
columns as its input columns and the roughly $h/r'$ thin rows within
the coarse row as its input rows. This gives the outer term
$T\!\left(T(n/r',v/r',r'),r',h/r'\right)$. The factor $r'$ accounts
for the contribution across all coarse rows, using the same
class-balancing argument as in Stage~B. Each column or row call
starts its own sequence of coarsenings with its own input strips.
The two calls handle edges between different cells in a common
coarse column or row. For points assigned to this scale in
different coarse rows and different coarse columns, a frontier
witness blocks the edge.

It remains to refine the selected set within each coarse cell.
Every point still active arrived on a frontier of a cell of the
preceding grid. In the $2\times2$ picture, a new cell therefore
contains points from at most eight old frontier chains, two from
each of its four constituent cells. Chan chooses the balanced
grids so that a new cell meets only a bounded number of preceding
cells, which gives the same constant-factor estimate. In each
coarse cell, take a longest chain among the selected points and
keep the points in positions $1,3,5,\ldots$ along it. This retains
a constant fraction of the selected points in the cell and
eliminates its remaining edges. The loss is absorbed in
$\Omega^*$ in \eqref{eq:chan-three}.

The minimum in (\ref{eq:chan-three}) comes from the distribution of points across the scales.
Each point is either assigned to the first scale at which it is
outside the frontiers or survives on the frontiers of the final
grid. There are $O(\log n)$ such groups, so one contains
$\Omega(n/\log n)$ points. If it is the group assigned to an
intermediate scale $r'$, the column, row, and cell steps give the
recursive term in \eqref{eq:chan-three}. If it is the final
frontier group, the diagonal argument of Stage~B partitions it
into $O(r)$ monotone chains and gives the term $\Omega^*(n/r)$.
The input determines which group is large, so the guarantee takes
the minimum over these possibilities.

Chan combines \eqref{eq:chan-three} with the Stage~B bound and the
bounds $T(n,v,h)\ge \max\{n/v,n/h\}$ obtained by taking a single thin
column or row. A computer-assisted analysis of the recurrence yields
an independent-set exponent greater than
$0.632$~\cite[Sections~2.3--2.4]{Chan}.

\subsection{A demonstration of the new argument}

As the new argument is somewhat complex, before presenting it we briefly present a `toy example' that already achieves an improvement -- an independent set of size $n^{2/3-o(1)}$, and that demonstrates some of the new ideas behind our argument. Note that the exact proof has a more complex structure, which uses directly layers A,B,C1,C2 presented above. Here, we present a simpler argument that nevertheless improves over the previously known bounds. 

\medskip \noindent \emph{The setting.} Consider the $r \times r$ grid decomposition described above. Using the coloring language, we present a coloring of $\D(P)$ in $\tilde{O}(r^{1/2+o(1)}+n/r)$ colors, where $\tilde{O}$ hides polylogarithmic (in $n$) factors. Substituting $r=n^{2/3}$, this yields a coloring in $n^{1/3+o(1)}$ colors. We achieve the coloring in two steps:
\begin{enumerate}
    \item We show that there exists a coloring $\varphi$ in $r^{1/2+o(1)}$ colors which takes care of all edges that join cells \emph{in different rows and different columns}. 

    \item We show that any coloring $\varphi$ in $f$ colors which takes care of all edges that join cells \emph{in different rows}, can be upgraded into a coloring of the entire $\D(P)$ in $\tilde{O}(f+n/r)$ colors.  
\end{enumerate}
To see how a combination of the two steps achieves the assertion, let $G_y$ be the subgraph of $\D(P)$ that consists of all edges between points in different rows, and let $G_{xy}$ be the subgraph of $G_y$ that consists of all edges between points in different columns. By Step~1, there exists a coloring of $G_{xy}$ in $r^{1/2+o(1)}$ colors. Hence, applying Step~2 to the graph $G_y$ (for which $G_{xy}$ consists of all edges between different columns), we obtain a coloring of $G_y$ in $\tilde{O}(f+n/r)$ colors. Applying Step~2 again, this time to the graph $\D(P)$, we obtain the asserted coloring of $\D(P)$ in $\tilde{O}(f+n/r)$ colors.

The first step essentially exists in Chan's work~\cite{Chan}; the novel step is the second one.
The important point here is that the cost of the upgrade from the `different rows and columns' setting to the full setting is \emph{additive} and not multiplicative (up to logarithmic factors). 

\medskip \noindent \emph{Step~1:} We obtain the upper bound on the chromatic number using a recursive formula. For $h,v \in \mathbb{N}$, let $T(h,v)$ denote the minimum number of colors in a coloring which takes care of all edges between points in different rows and columns, where there are $h$ rows and $v$ columns. We obtain a recursive formula for $T(h,v)$. Assume for simplicity that $h,v$ are powers of $2$ and set $m=\min(h,v)$. We claim that for any $r_0=2^{r_0'} \leq m$, we have
\begin{equation}\label{Eq:aux1}
T(h,v) \leq 8r_0 + 16\sum_{\{r:r_0 \leq r \leq m, r=2^k}T(v/r,r)T(r,h/r).
\end{equation}
We construct the coloring in $\log (m/r_0)$ steps where at the first step, we divide the vertex sets into $m$ rows and $m$ columns and at each step, we join pairs of adjacent rows and columns. We stop when there are $r_0$ rows and $r_0$ columns (where we can choose the value $r_0$). At each step, we color the points that were \emph{frontier points} until the previous step and stopped being frontier points, using a fresh palette of colors. As was explained above, edges between pairs of such points must be either within a row or within a column. We give every vertex three labels: a `column' label, a `row' label and a `cell internal label'. The column label takes care of all edges between two different cells in the same column. By the definition of $T$, in the step where there are $r$ rows and $r$ columns, we can color all vertices in each given column in $T(v/r,r)$ colors so that no edges between two different cells in the column will be monochromatic. We can reuse the same palette of colors in different columns, as long as only edges within a column are concerned. So, there are $T(v/r,r)$ column labels overall. Similarly, using $T(r,h/r)$ row labels we can take care of all edges between different cells in the same row. Finally, inside the same cell we can use the fact that all points we color now were frontier points in the previous stage to color all points within each cell in $16$ colors (two colors for each increasing/decreasing sequence of frontier points). These colors can be reused between different cells. Hence, by attaching the three labels to each point, we obtain a coloring in $16\cdot T(v/r,r)T(r,h/r)$ colors of all points in that step, that takes care of all edges. The points that remain frontier points at the end can be colored in $8r_0$ colors, as was described above. Hence, the total number of colors required for coloring all points is as given in~\eqref{Eq:aux1}.

The recursion formula can be easily extended to the general setting where $h,v$ are not powers of $2$. The extended recursion, with a proper choice of $r_0$, solves to $T(r,r) \leq r^{1/2+o(1)}$, as was described in~\cite[Section~2.4, Eq.~(9) of the full version]{Chan}.

\medskip \noindent \emph{Step~2:} We construct the coloring in $O(\log n)$ steps where the number of rows remains $r$ and the number of columns begins with $n$ and is reduced by a factor 2 at each step (by merging pairs of adjacent columns) until it reaches $r$. At each step, we color the points that were \emph{frontier points} until the previous step and stopped being frontier points, using a fresh palette of colors. Since the points that remain frontier points at the end can be colored in $O(n/r)$ colors as was described above, it suffices to show that in each step we need at most $\tilde{O}(K)$ colors, where $K=\max(f,2n/r)$. 

To construct the coloring within each step, we move back to the independent sets notation. Denote the set of vertices we have to color in a given step by $S$. We claim that for any $U \subset S$, there exists an independent set of size $\Omega(|U|/K)$ among the vertices of $U$. By taking such sets one by one, we obtain a coloring of $S$ in $\tilde{O}(K)$ colors.

We construct the set as follows. For each column, we take a uniform element $i \in \{1,2,\ldots,K\}$ and take all points in the column whose color in $\varphi$ is $i$. If $i>f$, we take no points. Then, we look at each row, and remove all the points in the row if it contains points in at least two different columns. Note that the remaining set contains only edges within the same cell of the grid. Indeed, as was shown above, edges between non-frontier points can be only within the same row or column. There are no edges between different cells in a row, since we removed all rows with points in more than one cell. For an edge between two points in a column, by the choice of the points, they have the same color in $\varphi$, and thus, by the assumption on $\varphi$, they must be in the same cell (since $\varphi$ takes care of all edges between different rows). Thus, only edges within the same cell remain. However, as was described above, since the points we consider were frontier points at the previous stage, all points in a cell belong to four monotone sequences, and hence by taking the largest sequence and taking every second point in it, we obtain an independent set while dropping only a constant part of the points.

Finally, we claim that the independent set we constructed contains at least $\Omega(|U|/K)$ points. Indeed, the probability that a point is chosen to the set is $1/K$. Assuming a point is chosen, it can be removed only if a point in the same row and another column was selected. There are only $n/r$ points in its row and each of them has independent probability of $1/K \leq r/2n$ to be selected, so by a union bound, the probability that the point is removed is at most $1/2$. Hence, we obtain an independent set of size $\Omega(|U|/K)$, as claimed.

\subsection{The new argument}

Now, we return to the series of `floors' -- A,B, C1 and C2 were presented above, and here we present our contribution -- floor D that achieves an independent set of size $n^{1-o(1)}$.

\paragraph{D. Our contribution.}
We use Chan's frontiers and identify the same two kinds of edges between coarse cells. Each nonterminal call starts a new series of coarsenings with its own fixed thin rows and columns. In our decomposition the coarse grids are nested, and each cell doubles its width and height in thin strips at each coarsening. We carry the frontier points forward within the call and assign all other active points to the current level. At every level we open new recursive calls in coarse columns and coarse rows on these assigned points. The points assigned to a coarse cell are on at most eight old frontier chains. We divide them into at most $48$ families. Within each coarse cell, the points of each family form an independent set
in the grid graph defined by the full input and the thin rows and columns
of the current call.
Of the $48$ possible families, $24$ are of type~1 and $24$ are of type~2.
The two types satisfy the following property.
\begin{equation*}\tag{$*$}\label{eq:star}
\begin{minipage}{.89\linewidth}
In a coarse cell, a type~1 family has at most one point per thin row, and a type~2 family has at most one point per thin column.
\end{minipage}
\end{equation*}
Fix a level and one family of type~1, and collect its points across the coarse cells. In each coarse column, partition these points into classes that are independent with respect to edges crossing its coarse rows. Choosing one class per column leaves only edges within a coarse row, between different coarse columns. Within a cell, the family already excludes edges. Across different rows and different columns, the frontier witness still blocks the edge. For type~2 we interchange the axes.

\begin{figure}[htbp]
\centering
\begin{tikzpicture}[x=.70cm,y=.64cm]
  \fill[gridshade] (0,0) rectangle (6,2);

  \draw[cellgrid]
    (1,0)--(1,4) (3,0)--(3,4) (5,0)--(5,4)
    (0,1)--(6,1) (0,3)--(6,3);
  \draw[coarsegrid] (0,0) rectangle (6,4);
  \draw[coarsegrid] (2,0)--(2,4) (4,0)--(4,4) (0,2)--(6,2);
  \node[figlabel,below] at (3,-.03) {One coarse row of the current grid};

  \draw[figarrow] (6.45,1)--(8.5,1);
  \node[figlabel,above] at (7.48,1.07) {project};

  \begin{scope}[xshift=6.3cm]
    \fill[gridshade] (0,0) rectangle (3,2);
    \draw[cellgrid] (1,0)--(1,2) (2,0)--(2,2) (0,1)--(3,1);
    \draw[coarsegrid] (0,0) rectangle (3,2);
    \node[figlabel,below] at (1.5,-.03) {Input to the next call};
  \end{scope}

  \foreach \x/\y/\z/\p in {.5/.5/.5/p,1.5/1.5/.5/q,2.5/.5/1.5/r,3.5/1.5/1.5/s,5.5/.5/2.5/t,4.5/1.5/2.5/u}{
    \fill[frontblue] (\x,\y) circle (1.8pt);
    \node[figlabel,anchor=west,inner sep=2.5pt] at (\x,\y) {$\p$};
    \begin{scope}[xshift=6.3cm]
      \fill[frontblue] (\z,\y) circle (1.8pt);
      \node[figlabel,anchor=west,inner sep=2.5pt] at (\z,\y) {$\p$};
    \end{scope}
  }
\end{tikzpicture}
\caption{The row projection for a type~1 family. Each pair of thin
columns in the shaded row becomes one column of the new grid.
The two points in each old coarse cell keep different thin-row indices.
The six points in the new grid can all be placed there before a class
is chosen in any column.}
\label{fig:projection}
\end{figure}
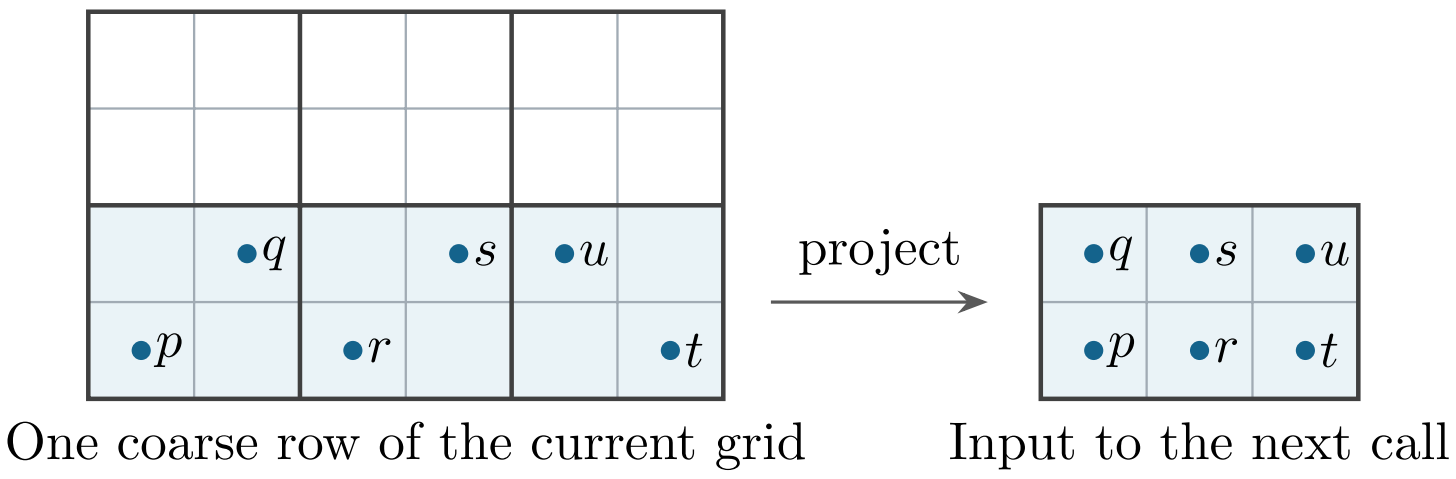

The next call in a coarse row keeps the coarse-column index and the thin-row index of each point. The rule \eqref{eq:star} ensures that two points of the family cannot be sent to the same position in the new grid. Figure~\ref{fig:projection} shows this operation. An edge being passed to the row call is still an edge in its new grid. Its endpoints differ in both retained indices, and a point strictly inside the projected bounding rectangle would have given a blocker before projection.

In the representative-row description of C2, the row call acts on the points that actually arrive after the column choices. We prepare the row grid on all points of the family that could arrive under any of these choices. We compute the coarsenings, frontiers, families, and independent classes of the next call on this full set, and continue preparing grids down to a prescribed stopping size. We then choose one class uniformly and independently in every relevant strip of every call. A point stays only if each of its prescribed choices is made.

Fix a \emph{sequence}, meaning the successive coarse grid dimensions and family numbers of a point's calls, through termination. Consider a sequence that stops at the prescribed grid size. There can be many individual grids following this sequence, for example one for each of several coarse rows. Let $N$ be the number of input points following the sequence across all those grids. We use a common number $f_i$ of classes at step $i$ of the sequence, padding with empty classes as needed. If $M=\prod_i f_i$, a point survives with probability $1/M$.

An edge can survive only if its endpoints use separate choices at each step. In a type~1 step, for instance, a surviving edge joins two different coarse columns and is passed to a common row call as an edge. This continues through all the calls in the sequence. An edge survives with probability at most $1/M^2$. Moreover, any pair that can survive as an edge must reach the same final grid, where \eqref{eq:star} guarantees one point per position. If each final grid has $A$ positions, a point has at most $A-1$ neighbors that can survive with it. Consequently the expected number of surviving points is $N/M$, and the expected number of surviving edges is at most $NA/(2M^2)$.

If $A\le M$, deleting an endpoint of each surviving edge leaves at least $N/(2M)$ independent points for some outcome. If $A>M$, retain each survivor with an additional independent probability $M/A$ before making the deletions. The same count gives $N/(2A)$ points. In either case we obtain at least
\[
     \frac{N}{2\max\{M,A\}}.
\]
Thus a product of costs for the column choices can be compared directly with the size of the final grid. We choose rectangular coarse grids so that at each step the first call and the continuation each use about half of the current logarithmic grid area. We stop when the remaining logarithmic area is of order $\log n/\log\log n$. The area left over at that point contributes to $A$, while the product $M$ charges only the first grids. The room left in the product closes the induction.

\medskip

\paragraph{Why Stage~D gives a subpolynomial bound.}
Chan~\cite[Sections~2.1 and~2.3]{Chan} randomizes the column class
labels to control how many points enter each row call. He then
solves the row subproblem on the points that reach it, and the
resulting bound multiplies the costs of the column and row calls.
In Stage~D, we prepare each continuation subproblem in advance on
all points of the family that can reach it. This fixes each point's
path and the class choices it needs to survive, even if we reveal
those choices one at a time. The geometric decomposition then lets
us track both endpoints of an edge through several recursive calls
and bound how many edges survive. This bound gives the stopping rule
that makes the subpolynomial estimate possible.

\paragraph{Organization.}
Section~\ref{sec:proof} defines the grid problem, gives the decomposition and the survival argument, and proves Theorems~\ref{thm:independent} and~\ref{thm:color}. Section~\ref{sec:applications} proves the algorithmic consequences in Theorem~\ref{thm:applications}. Appendix~\ref{sec:refinement} sharpens the upper bound by tuning the projected grid sizes.

\section{Proof of the independent-set bound}\label{sec:proof}

\subsection{The input to a grid call}\label{sec:model}

Write $[v]=\{1,\ldots,v\}$. The input of a grid call is a set $P\subseteq[v]\times[h]$ of occupied positions. The input columns and rows are the \emph{thin columns} and \emph{thin rows} of that call. In its graph $G(P)$, positions $p,q$ are adjacent if they are in different thin columns and different thin rows, and there is no occupied position strictly between them in both coordinates. The strict inequalities let us use the same graph definition after grouping thin strips. For $0\le n\le vh$, let $T(n,v,h)$ be the minimum of $\alpha(G(P))$ over all $n$-position inputs, with $T(0,v,h)=0$. Also let $F(v,h)$ be the least integer such that every input on this grid splits into at most $F(v,h)$ independent classes. Thus
\begin{equation}\label{eq:grid-base}
    T(n,v,h)\ge \frac{n}{F(v,h)},\qquad F(v,h)\le\min\{v,h\}.
\end{equation}
The second inequality follows by taking all the thin rows, or all the thin columns, as the classes. Empty strips are allowed and either grid dimension can be increased by padding.

For an original planar point set, replace its coordinates by their respective ranks, ordering each tie arbitrarily. Each original edge is preserved in $G$ on the rank grid. Indeed, every third point was strictly outside the closed bounding rectangle on at least one axis, and its corresponding strict inequality survives ranking. We can therefore work on an $n\times n$ grid and transfer any independent set or partition back to the original set.

Two operations preserve every edge whose endpoints still have different indices on both axes. We may restrict the support, since deleting positions cannot create a blocker. We may also project by grouping consecutive indices on one or both axes. A position strictly inside the projected rectangle would have a preimage strictly inside the old rectangle. These statements apply even when several positions of a support project to the same occupied position. Whenever we restrict a graph without rebuilding it, $G(P)[U]$ denotes the induced graph on $U\subseteq P$, with adjacency still tested against the full support $P$.

\subsection{Coarsening and the two types}\label{sec:geometry}

Consider a dyadic grid with dimensions $2^a\times 2^b$. Its \emph{logarithmic area} is $s=a+b$, the base-two logarithm of the number of positions. If either dimension is one, \eqref{eq:grid-base} gives a single independent class. Otherwise fix an integer $u$ with $0<u<s$. We will construct two projections of complementary logarithmic areas $u$ and $s-u$. The main bound uses $u=s/2$ when $s$ is even.

Use all pairs of integers $(x,y)$ satisfying
\begin{equation}\label{eq:levels}
    x-y=a-u,\qquad 0\le x\le a,\quad 0\le y\le b.
\end{equation}
At level $(x,y)$, divide the thin columns into $2^x$ consecutive groups of equal size, and the thin rows into $2^y$ consecutive groups of equal size. These groups are the \emph{coarse columns} and \emph{coarse rows} at that level. Their intersections are the coarse cells. Start with the largest pair in \eqref{eq:levels}, and then decrease both indices by one at a time. The first pair has $x=a$ or $y=b$, so a coarse cell begins with one thin column or one thin row. The last pair has $x=0$ or $y=0$. Between successive levels, four old cells merge into one. The thin indices of the input stay fixed throughout these coarsening levels.

Initially all positions of $P$ are active. In each coarse cell, mark its two frontiers among the active positions in the cell. As in Section~\ref{sec:overview}, a northeast frontier point has no active point in its cell strictly to its right and above it, and a southeast frontier point has no such point strictly to its right and below it. Carry every marked point to the next level. Assign every unmarked active point to the current level and remove it from the active set. The points still marked after the last level form a separate set. At the first level there are no assignments because every cell has a single thin row or column. At each later level, the active positions in a cell lie on the two frontiers of each of its four child cells.

Each frontier is a weakly monotone chain. For example, if two northeast frontier positions have different first indices, the position further to the right has second index at most that of the position on the left. Ties can be ordered monotonically within the same thin column. Thus the positions assigned to a coarse cell are covered by at most eight weakly monotone chains. Figure~\ref{fig:frontier-chain-ranks}(a) shows the two frontiers of each child cell. Number the chains consistently by child cell and frontier, and assign positions in overlapping chains to the first applicable chain. Restrict each chain to the positions assigned to it at this level.

\begin{figure}[!htb]
\centering
\begin{tikzpicture}[
  x=1.12cm,y=.80cm,
  chainpoint/.style={text=white,inner sep=0pt,minimum size=15pt,font=\small\bfseries},
  rowfirst/.style={chainpoint,circle,fill=frontblue},
  rowrepeat/.style={chainpoint,rectangle,fill=frontred}
]
  \fill[gridgray!10] (.5,.5) rectangle (6.5,4.5);
  \fill[gridshade] (.5,1.5) rectangle (6.5,2.5);
  \foreach \x in {1.5,2.5,3.5,4.5,5.5}{
    \draw[cellgrid] (\x,.5)--(\x,4.5);
  }
  \foreach \y in {1.5,2.5,3.5}{
    \draw[cellgrid] (.5,\y)--(6.5,\y);
  }
  \draw[coarsegrid] (.5,.5) rectangle (6.5,4.5);
  \foreach \x in {1,...,6}{
    \node[figlabel,below] at (\x,.5) {\x};
  }
  \foreach \y in {1,...,4}{
    \node[figlabel,left] at (.5,\y) {\y};
  }
  \node[figlabel] at (-.58,2.5) {Thin row};
  \node[figlabel] at (3.5,-.26) {Thin column};

  \foreach \x/\y/\pos in {1/1/1,2/2/3,4/3/6,5/4/7}{
    \node[rowfirst] (chain-\pos) at (\x,\y) {\pos};
  }
  \foreach \x/\y/\pos in {2/1/2,3/2/4,4/2/5,6/4/8}{
    \node[rowrepeat] (chain-\pos) at (\x,\y) {\pos};
  }
  \foreach \pointA/\pointB in {1/2,2/3,3/4,4/5,5/6,6/7,7/8}{
    \draw[figarrow] (chain-\pointA)--(chain-\pointB);
  }

  \fill[frontblue] (2.14,-.88) circle (2.8pt);
  \node[figlabel,anchor=west] at (2.28,-.88) {Type 1};
  \node[fill=frontred,inner sep=0pt,minimum size=5.6pt] at (4.12,-.88) {};
  \node[figlabel,anchor=west] at (4.26,-.88) {Type 2};
\end{tikzpicture}
\caption{The type split in one weakly monotone chain within a coarse cell.
The circles mark the first point in each thin row (type~1). The squares
mark the remaining points (type~2), each the first point in its thin
column.}
\label{fig:chain-types}
\end{figure}
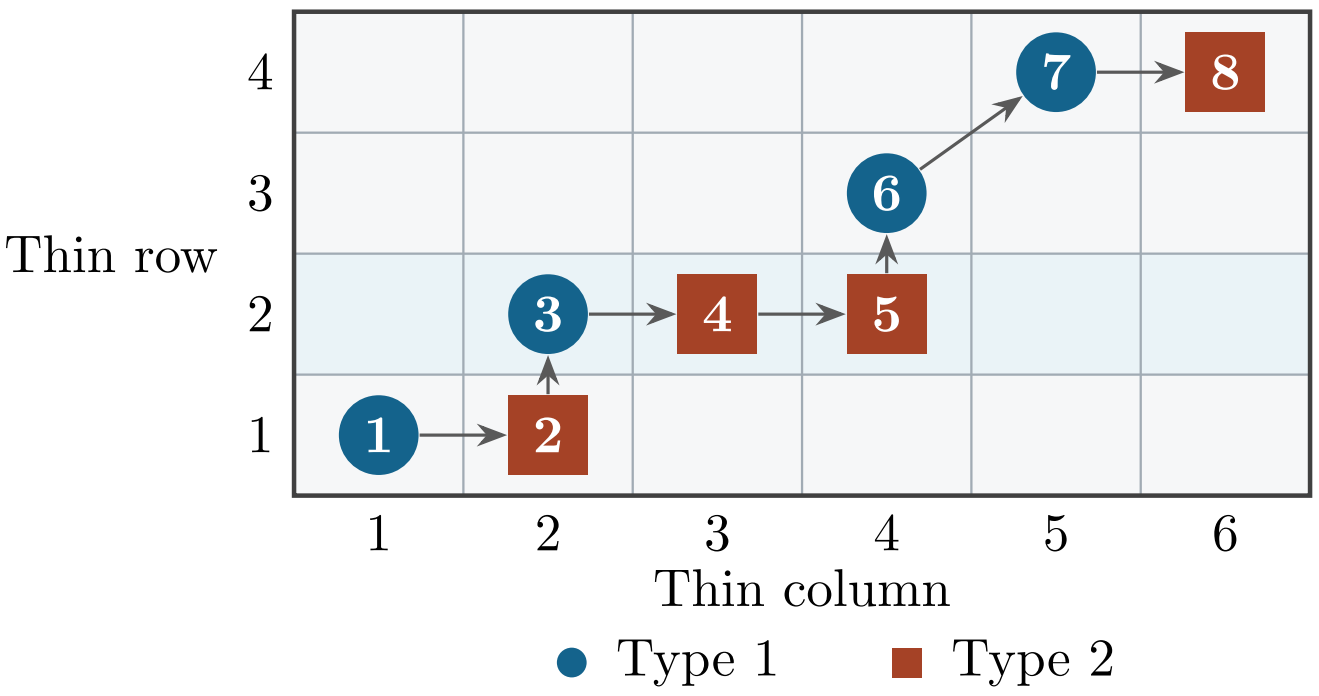

\begin{lemma}\label{lem:chains}
A weakly monotone chain of distinct positions can be partitioned into three independent classes in the grid graph. It also splits into type~1 and type~2 positions, with at most one type~1 position per thin row and at most one type~2 position per thin column.
\end{lemma}
\begin{proof}
Reflect a coordinate if needed so that the chain is weakly increasing in both coordinates. Let $\ell(p)$ be the maximum length of a subchain ending at $p$ that is strictly increasing on both axes. These lengths are nondecreasing along the weak chain, since the last point of a strict subchain can be replaced by any later point. If $p$ precedes $q$ and differs from $q$ in both coordinates, then $\ell(q)\ge\ell(p)+1$. Suppose they have the same residue modulo~$3$. A longest strict subchain ending at $q$ has two predecessors of $q$ whose lengths exceed $\ell(p)$, because $\ell(q)\ge\ell(p)+3$. The earlier one follows $p$ in the weak chain. The later one is then strictly between $p$ and $q$ on both axes. It blocks $pq$, so the residue classes are independent. Figure~\ref{fig:frontier-chain-ranks}(b) illustrates the blocking point.

Declare the first position in each thin row to be of type~1. Any other position has the same thin row as its predecessor. It must have entered a new thin column, since the positions are distinct and the column index is monotone. Each such position is therefore the first in its thin column. They are the positions of type~2. Figure~\ref{fig:chain-types} shows the split along one chain.
\end{proof}

\begin{figure}[!htb]
\centering
\begin{tikzpicture}[x=.78cm,y=.73cm]
  % The four child cells.
  \fill[gridgray!10] (0,0) rectangle (6.5,4);
  \foreach \childx/\childy in {0/0,3.25/0,0/2,3.25/2}{
    \begin{scope}[shift={(\childx,\childy)}]
      \draw[teal!80!black,line width=.8pt]
        (.42,1.55)--(1.40,1.32)--(2.83,1.01);
      \draw[frontred,line width=.8pt]
        (.85,.37)--(2.11,.62)--(2.83,1.01);
      \fill[teal!80!black] (.42,1.55) circle (2.1pt)
        (1.40,1.32) circle (2.1pt);
      \fill[frontred] (.85,.37) circle (2.1pt)
        (2.11,.62) circle (2.1pt);
      \draw[frontred,fill=teal!80!black,line width=.75pt]
        (2.83,1.01) circle (2.3pt);
      \fill[gridgray] (1.75,.88) circle (2.1pt);
    \end{scope}
  }
  \draw[coarsegrid] (0,0) rectangle (6.5,4);
  \draw[coarsegrid] (3.25,0)--(3.25,4) (0,2)--(6.5,2);
  \node[figlabel] at (3.25,4.45) {(a) Frontiers before merging};
  \fill[teal!80!black] (.10,-.41) circle (2.1pt);
  \node[figlabel,anchor=west] at (.24,-.41) {Northeast frontier};
  \fill[frontred] (.10,-.93) circle (2.1pt);
  \node[figlabel,anchor=west] at (.24,-.93) {Southeast frontier};

  % The strict subchain and the blocker in the bounding rectangle.
  \begin{scope}[xshift=6.3cm,yshift=-.365cm,x=.87cm]
    \fill[gridgray!10] (.5,.5) rectangle (4.5,4.5);
    \fill[gridshade] (2,1) rectangle (4,4);
    \foreach \i in {1.5,2.5,3.5}{
      \draw[cellgrid] (\i,.5)--(\i,4.5) (.5,\i)--(4.5,\i);
    }
    \draw[coarsegrid] (.5,.5) rectangle (4.5,4.5);
    \foreach \i in {1,...,4}{
      \node[figlabel,below] at (\i,.5) {\i};
      \node[figlabel,left] at (.5,\i) {\i};
    }
    \draw[frontblue,line width=.85pt] (2,1) rectangle (4,4);
    \draw[gridgray!80!black,dashed,line width=.75pt]
      (1,1)--(2,2)--(3,3)--(4,4);
    \foreach \x/\y/\point/\rank/\ink/\labelx/\labely in {
      1/1/a/1/gridgray!80!black/1.12/.77,
      2/1/p/1/frontblue/2.12/.77,
      2/2/z/2/frontred/2.12/1.77,
      3/3/w/3/teal!80!black/3.00/2.68,
      4/4/q/4/frontblue/4.58/4.00}{
      \draw[white,fill=\ink,line width=.45pt] (\x,\y) circle (2.9pt);
      \node[figlabel,text=\ink,anchor=west,inner sep=.65pt]
        at (\labelx,\labely) {$\point\ (\rank)$};
    }
    \node[figlabel] at (2.5,4.95) {(b) Ranks within one chain};
    \draw[gridgray!80!black,dashed,line width=.75pt] (.30,-.43)--(.95,-.43);
    \node[figlabel,anchor=west] at (1.02,-.43) {Strictly increasing subchain};
  \end{scope}
\end{tikzpicture}
\caption{Frontiers and ranks in the coarsening step.
(a) The two frontiers of each child cell yield at most eight chains
across the four children. The gray points were assigned to the preceding
level. (b) The numbers give the ranks $\ell(\cdot)$ within one weakly
monotone chain. The points $p$ and $q$ have the same residue modulo~$3$.
The point $z$ lies on the boundary of their bounding rectangle, and $w$
lies strictly inside it and blocks $pq$.}
\label{fig:frontier-chain-ranks}
\end{figure}
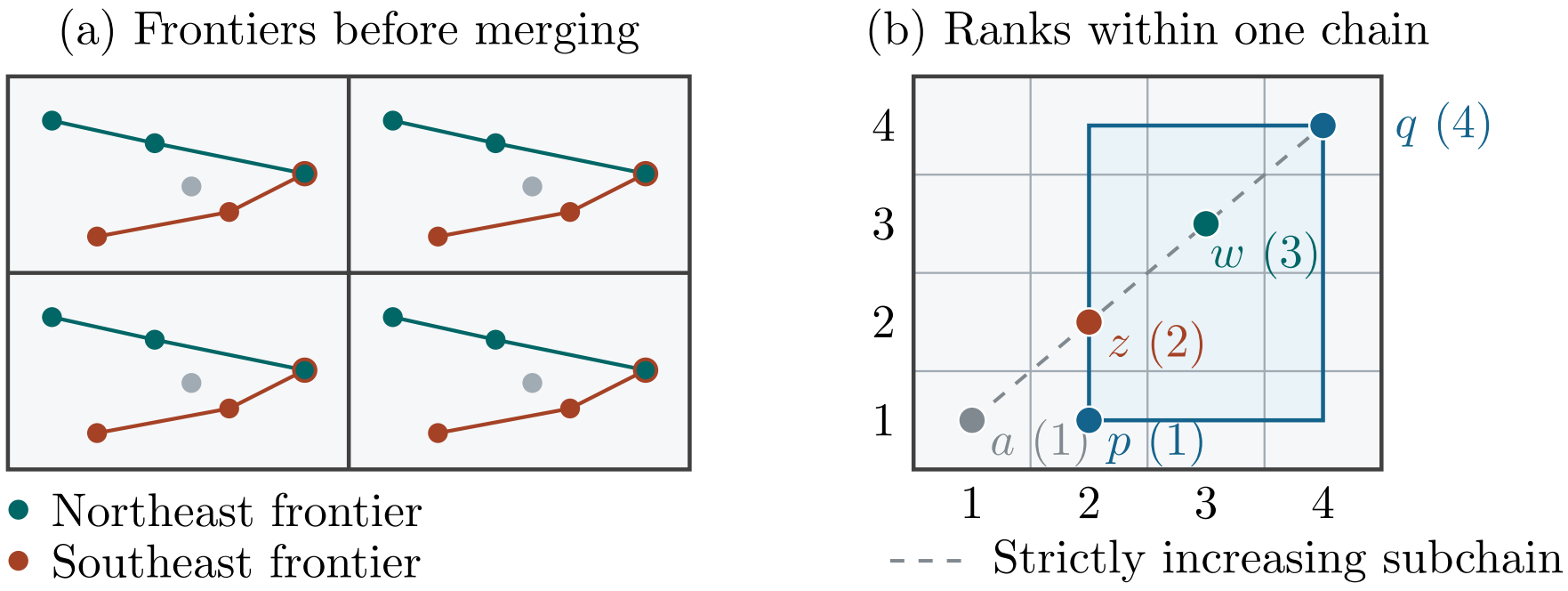

Give a point its family number from the chain number, its residue modulo~$3$, and its type. The same numbering is used in all coarse cells. There are at most $8\cdot3\cdot2=48$ families among the points assigned to a level. Within a cell one family is independent, and the uniqueness in \eqref{eq:star} holds.

If $p,q$ are assigned to the same level and are in both different coarse rows and different coarse columns, they cannot form an edge of $G(P)$. To see this, put the left endpoint first. If $q$ is higher than $p$, use a point strictly to the northeast of $p$ in its cell. If $q$ is lower, use a point strictly to the southeast. The witness exists because $p$ lay outside both frontiers of the active points. It lies strictly between $p$ and $q$ on both axes, and belongs to the full support $P$.

\subsection{The two projections}\label{sec:projection}

Fix a coarsening level and a family of type~1. Restrict attention to that family across all coarse cells at the level. For each coarse column, form the \emph{first grid} by mapping each position to
\[
  (\text{thin column within the coarse column},\ \text{coarse row}).
\]
Its dimensions are $2^{a-x}\times 2^y$. Partition the projected support into independent classes, and give every original position the class of its image. An edge in one coarse column between distinct coarse rows survives this projection. Its endpoints differ on both projected axes, since we work within a single coarse column and they already differed in their thin-column indices.

For each coarse row, form its \emph{continuation grid} on all positions of the family by mapping each position to
\[
  (\text{coarse column},\ \text{thin row within the coarse row}).
\]
This grid has dimensions $2^x\times 2^{b-y}$. The projection is injective within the coarse row. Two preimages of the same position would be in one coarse cell in the same thin row, which is excluded by \eqref{eq:star}. If we keep just one first class per coarse column, any edge that remains lies in a common coarse row and crosses between coarse columns. The other types of pairs were handled either by the family partition, by the frontier witness, or by the first classes. A remaining edge maps to an edge in its continuation grid, by preservation of edges with distinct projected indices. The case of type~2 interchanges the two projections and the two kinds of strips. In particular, the two available logarithmic areas for the first and continuation grids are
\begin{equation}\label{eq:logareas}
   (a-x)+y=u,\qquad x+(b-y)=s-u,
\end{equation}
in this order for type~1 and the opposite order for type~2. They are independent of the level by \eqref{eq:levels}.

\paragraph{The frontiers carried past the last level.}
If the last level has $x=0$, each coarse row consists of just one cell. In each row partition the two carried frontiers into at most six classes, using Lemma~\ref{lem:chains} on each frontier. Use the same six indices in all rows. For pairs in different coarse rows, project to $(\text{thin column},\text{coarse row})$ and use an independent partition of that grid. All cross-row edges are preserved in the projection. The tuple of the local class and the projected class gives at most $6F(2^a,2^y)$ classes for the carried set. Its projected logarithmic area is $a+y=u$. If $y=0$, transpose the argument to get $6F(2^x,2^b)$, with projected logarithmic area $s-u$. When both apply, fix either one. This accounts for all points carried out of the coarsening levels.

\subsection{Preparing the calls and counting surviving edges}\label{sec:probability}

Start with a grid of logarithmic area $S$. In each new call, its input rows and columns become the thin rows and columns for that call. If the grid has one row or column, use that fact to stop. Otherwise a fixed numerical rule either stops according to grid size or chooses how to split the current logarithmic area $s$ into the two values in \eqref{eq:logareas}. The rule can depend on the previous dimensions and types, and is fixed independently of the point sets. We will specify it in the induction. First-grid partitions use the inductive bound. Each such partition is computed on its own full projected support. Its computation starts a separate call with a fresh coarsening series if the input is nonterminal.

In a split call, run the whole series of coarsening levels with the thin indices fixed. At each level and for each family, prepare the first-grid partitions and send all its points to the appropriate continuation grids. Points carried past the last level terminate with the partition described in Section~\ref{sec:projection}. Recursively prepare all the continuation grids on their full supports, including points that later choices might remove. At each level of this recursion a point belongs to only one continuation, or has already reached a stopping case.

A \emph{sequence} records, in order, the pair consisting of the coarse grid dimensions and the family number used at each continuation step, and the final stopping case. It omits the indices of the strips where the points lie. Under one sequence, the dimensions at a given step are the same in every grid, by \eqref{eq:logareas} and the two explicit projections. The first grids for that step therefore admit a common bound on the number of classes. Use the same number $f_i$ of classes in every relevant strip at step $i$, by padding the partitions with empty classes. For a fixed sequence with $j$ continuation steps, write $M=\prod_{i=1}^j f_i$, with the empty product equal to $1$.

Each call in an individual continuation grid has its own strip choices. For a given sequence, draw one uniform class index independently in each designated strip of every call. This means a separate random variable for each step, each individual grid with its ancestry, and each designated strip of that grid. Retain a point if all its classes are chosen. Each point uses one variable at each step, so its survival probability is $1/M$.

\begin{lemma}\label{lem:survival}
Fix a sequence ending at a grid-size stop, with $A$ positions per final grid. Any subset of $N$ original points following that sequence contains an independent set in the starting graph of size at least $N/(2\max\{M,A\})$.
\end{lemma}
\begin{proof}
Consider an edge of the starting graph with both endpoints in the subset. If some outcome keeps both endpoints, apply the one-step edge statement from Section~\ref{sec:projection} in the first call and then in their common continuation. At every step the endpoints must use different designated strips and must enter the same continuation grid as an edge. The preparations are fixed. Thus those separate strip variables are independent, and the probability that both endpoints survive is $1/M^2$. An edge for which simultaneous survival is impossible has probability zero.

Along this common sequence, the continuation projections are injective in each individual grid. At most $A$ of the original points can reach a given final grid. In particular each point has at most $A-1$ neighbors with which it can survive. Let $Z$ count surviving points and $Y$ count surviving edges of the starting graph induced by the subset. Linearity of expectation gives
\begin{equation}\label{eq:expectations}
    \E Z=\frac{N}{M},\qquad \E Y\le\frac{NA}{2M^2}.
\end{equation}
If $A\le M$, then $\E(Z-Y)\ge N/(2M)$. Some outcome has $Z-Y$ at least this large. Removing one endpoint for every surviving edge deletes at most $Y$ points. If $A>M$, independently retain each survivor with probability $M/A$ before deleting endpoints. The new expected counts are $N/A$ and at most $N/(2A)$, so the same deletion argument leaves at least $N/(2A)$ points in some outcome.
\end{proof}

For a sequence ending in a carried set, fix the partition of each such set into at most $K$ classes by Section~\ref{sec:projection}. Pad to a common $K$. Assign each point the tuple of its first class indices followed by its terminal class index. Points with the same tuple form an independent class in the starting graph. Indeed, if they were endpoints of an edge, their first choices could be satisfied simultaneously. The edge would enter their common terminal grid and its endpoints would have different terminal indices. There are at most $MK$ tuples. A sequence ending in a one-row or one-column grid is handled in the same way with $K=1$.

Suppose there are at most $d$ continuation steps. Each call offers at most $1+S$ coarsening levels and at most $48$ families per level. Since there are three final stopping cases, there are at most $[C_0(1+S)]^{d+1}$ sequences for some absolute $C_0$. Within each sequence of Lemma~\ref{lem:survival}, repeated removal gives $O((1+S)\max\{M,A\})$ independent classes. The lemma applies to every remaining subset using the same preparations. We take the union of the partitions over all sequences, with separate class indices for distinct sequences.

We can summarize the bound in logarithmic units. On a sequence, charge $\log_2 f_i$ for each first-grid partition. At a carried-set stop, include in the charge the logarithm of the partition bound for the single projected grid of the carried set. Write $Q$ for the sum of the charges along the sequence. At a grid-size stop write $W=\log_2 A$ for the final logarithmic area. The preceding arguments give, with $S=a+b$,
\begin{equation}\label{eq:charges}
\log_2 F(2^a,2^b)\le
\max_{\text{sequences}}
\begin{cases}
   \max\{Q,W\}, & \text{at a grid-size stop},\\
   Q, & \text{at either other stop}
\end{cases}
+O((d+1)\log(2+S)).
\end{equation}
The error includes the factor of six for a carried set, the greedy removal at a grid-size stop, and the sum over sequences. In particular, a grid-size stop uses the larger of $Q$ and $W$. Solving that final grid as one more independent partition would have charged an additional term.

\subsection{The balanced induction}\label{sec:induction}

First suppose the starting logarithmic area is $S=2^m$. For every nonterminal split take $u=s/2$. The two projected grids then both have logarithmic area $s/2$, regardless of the coarsening level or family type. The projected grid for a carried set has this area as well. Put
\[
  B_m=\max_{a+b=2^m}\log_2 F(2^a,2^b).
\]
We prove $B_m\le C2^m/m$ for all integers $m\ge1$, with $C$ an absolute constant. Use the one-coordinate partition bound $F(v,h)\le\min\{v,h\}$ for a bounded initial range. For sufficiently large $m$, set
\[
   d=\left\lfloor\log_2(m/16)\right\rfloor.
\]
Stop by grid size after $d$ continuation steps. This leaves $W=S2^{-d}$, with $16/m\le 2^{-d}<32/m$. Earlier stops arise from a carried set or a one-coordinate grid.

By induction the logarithmic charge for a first-grid partition at step $i$ is at most $B_{m-i}$. A carried-set stop at depth less than $d$ uses the next half-size charge. Thus all charges on any sequence satisfy
\begin{align*}
   Q &\le \sum_{i=1}^d B_{m-i}
       \le \frac{CS}{m}\sum_{i=1}^d 2^{-i}\left(1+\frac{2i}{m}\right)\\
     &\le \frac{CS}{m}\left(1-2^{-d}+\frac4m\right)
       \le \frac{CS}{m}\left(1-\frac{12}{m}\right).
\end{align*}
Here $d\le m/2$ for large $m$ and $\sum_{i\ge1}i2^{-i}=2$. The term $1-2^{-d}$ reflects the area left for the grid-size stop. With $C\ge64$, the other term in the maximum, $W<32S/m$, is also below the target $CS/m$. The remaining error in \eqref{eq:charges} is $O(m\log m)=o(S/m^2)$ and fits in the margin. Choosing $C$ larger if needed covers the bounded initial range and closes the induction.

For other grid sizes, pad each side up to a power of two and then increase one side until $S$ is a power of two. The latter step increases the logarithmic area by a factor less than two. It follows that for all grid sizes, with $S=\log_2(vh)$,
\begin{equation}\label{eq:coarsebound}
   \log_2 F(v,h)=O\!\left(\frac{S}{\log(2+S)}\right).
\end{equation}
Applying this to the $n\times n$ rank grid of Section~\ref{sec:model} gives the partition in Theorem~\ref{thm:color}. A largest class gives Theorem~\ref{thm:independent}.

\section{Applications}\label{sec:applications}

\paragraph{Constructing a partition.}
The geometric steps of the proof are polynomial in the area of a grid. The choices in Lemma~\ref{lem:survival} can be made by conditional expectation, using the score $Z-Y$ after including the extra thinning when needed. For any partial assignment of the random variables, its conditional expectation is a sum over vertices and edges. Each summand can be calculated from the class indices required by its one or two endpoints. Two incompatible requirements on one variable contribute zero. At each step try all values of the next variable and fix one that keeps the conditional expectation from decreasing. At the end delete one endpoint of each remaining edge. The class counts and thinning probabilities have polynomial bit complexity since the sum of the logarithmic areas paid along a sequence is at most the starting area in logarithmic units.

For a root grid of logarithmic area $S$, there are at most $2^S$ occupied positions across the individual continuation grids at any fixed depth. All work outside the inductive calls for first grids and carried-front grids is $2^{O(S)}$, including the repeated deletions on fixed preparations. The inductive calls each have logarithmic area at most $S/2$ and number $2^{O(S)}$. The resulting time bound is $2^{O(S)}$. The padded rank grid has $S=O(\log n)$, so the proper coloring in Theorem~\ref{thm:applications} is deterministic and polynomial-time.

\paragraph{Conflict-free coloring.}
Use the standard removal argument of Even et al.~\cite{EvenEtAl} and Har-Peled and Smorodinsky~\cite{HarPeledSmorodinsky}. Repeatedly find an independent set in the Delaunay graph of the current points and give it a fresh color. Every rectangle containing at least two current points contains a Delaunay edge of the current graph. For example, a pair of minimum $\ell_1$ distance among its points has an empty bounding rectangle. At the last removal that touches a given rectangle, all its remaining points are removed together. Independence forces exactly one such point, so its color occurs uniquely there. By Theorem~\ref{thm:independent}, the number of removals is at most a logarithmic factor times $\exp(O(\log n/\log\log n))$, which proves the conflict-free part of the theorem.

\paragraph{Discrete independent set.}
We use Chan's LP-rounding approach~\cite[Section 4]{Chan}. The planar case of his Proposition 3.3 gives, for any $s$ points and $k\ge2$, a subset of size $\Omega(s/(k\log(2s)))$ that meets every rectangle containing at most $k$ of the $s$ points in at most two points. Apply our independent-set algorithm on that subset. A rectangle initially containing at most $k$ points now meets the resulting set in at most one point. Repeated removal partitions the initial $s$ points into
\begin{equation}\label{eq:shallowclasses}
   k\exp\!\left(O\!\left(\frac{\log s}{\log\log s}\right)\right)
\end{equation}
classes with this property. At each removal the rectangles that were initially of size at most $k$ remain of size at most $k$. Coordinate ties cause no problem for the planar reduction, since breaking ties by ranks preserves each rectangle trace as a rectangle trace.

Let $x_p$ be a solution of the relaxation with constraints $0\le x_p\le1$ and $\sum_{p\in R}x_p\le1$ for every input rectangle $R\in\calR$. Maximize $\sum_p w_p x_p$, and denote its optimum by $L$. Sample points independently with probabilities $x_p$, obtaining $U$, and let $\mu=\sum_p x_p$. With constant probability $w(U)\ge L/2$, $|U|\le 8\mu$, and each input rectangle contains $O(\log(2+\mu))$ sampled points. For the weight bound we may return the heaviest point if its weight is at least $L/16$. Otherwise the variance of $w(U)$ is less than $L^2/16$, and Chebyshev's inequality gives failure probability at most $1/4$. Markov's inequality gives failure probability at most $1/8$ for the cardinality bound.

For the bound in rectangles, if an input rectangle contains at least $k$ sampled points, at most four of them determine the bounding box of all its sampled points. Consider proposed sets $D$ of at most four such points whose box is contained in an input rectangle. Conditional on $D\subseteq U$, the expected number of other sampled points in its box is at most $1$ by the LP constraint. The exponential-moment bound on this count gives probability at most $\exp(e-1+4-k)$ of at least $k-|D|$ others. Also $\sum_{|D|=j}\Pr(D\subseteq U)\le\mu^j/j!$. Summing over $1\le j\le4$, we obtain failure probability at most $1/8$ for $k$ a sufficiently large multiple of $\log(2+\mu)$.

Use \eqref{eq:shallowclasses} on the successful sample and return its heaviest class. This is feasible and has weight at least $L/\exp(O(\log n/\log\log n))$, since $\mu\le n$. In the unweighted case $\mu=L$ and $|U|=O(L)$, so the guarantee is $L/\exp(O(\log L/\log\log L))$. For any fixed constant in this expression, the guarantee as a function of $L$ is eventually increasing. Since $L\ge\OPT$, this gives the stated output-sensitive factor, with bounded optima covered by a constant. Checking the sample conditions and using \eqref{eq:shallowclasses} take polynomial time. Repeating until a sample succeeds gives expected polynomial time.

\paragraph{AI statement.}
The author used GPT-6.2 Astra and GPT-6.2 Sol in an extended discussion to develop the results and proofs in this paper. The author rewrote the main part of the paper and edited the rest of the proof.

\appendix
\section{A refinement of the logarithmic bound}\label{sec:refinement}

\begin{theorem}\label{thm:refinement}
There is an absolute constant $c>0$ such that, for all sufficiently large $n$,
\[
    \log X(n)\le
       \frac{4\log 2\,\log n}
            {\log\log n+c(\log\log\log n)^2}.
\]
In particular, $\log X(n)\le (4\log 2+o(1))\log n/\log\log n$.
\end{theorem}

The freedom to prescribe the two logarithmic areas in \eqref{eq:logareas} lets us tune the stopping size more closely. Divide the initial integer logarithmic area $S$ into $K$ integer parts of sizes $\lfloor S/K\rfloor$ and $\lceil S/K\rceil$. At a call with at least two parts, split the list into two lists whose sizes differ by at most one. Use the sums of the two lists as the two projected logarithmic areas. One list is used for the first partition, and the other goes to the continuation. At a carried-set stop, we count its standalone projected grid as one final charge. At a singleton list stop according to grid size. A one-coordinate grid may stop sooner.

\paragraph{The entropy of the charged areas.}
Write $x_i$ for the fraction of $S$ used for the $i$th charge along a sequence and $r=1-\sum_i x_i$ for the fraction left out of the charges. Then $r\ge 1/K-1/S$. At a grid-size stop $r\le 1/K+1/S$. Set $\gamma=2\log2$ and let $s_2(k)$ count the ones in the binary expansion of a nonnegative integer $k$. We use the estimates
\begin{equation}\label{eq:entropy}
\begin{split}
E:=\sum_i x_i\log(1/x_i)&\le \gamma-\frac{\log2}{K}\bigl(1+s_2(K-1)\bigr)
                             +O(K\log K/S),\\
\sum_i x_i\log^2(1/x_i)&=O(1).
\end{split}
\end{equation}
To see the first bound, extend a partial sequence of list splits to a singleton. This can only increase the sum defining $E$. If $w_j$ is the fraction of area in the remaining list after $j$ splits, then $w_0=1$ and $w_j\le\lceil K/2^j\rceil/K+K/S$. Writing $H_2(t)=-t\log t-(1-t)\log(1-t)$, the entropy contributions telescope as
\[
 E+r\log(1/r)=\sum_{j<\mathrm{depth}} w_j H_2(w_{j+1}/w_j)
    \le (\log2)\sum_{j<d}\left(\frac{\lceil K/2^j\rceil}{K}+\frac{K}{S}\right),
 \qquad d=\lceil\log_2 K\rceil.
\]
The sum of the ceilings is $d+2(K-1)-s_2(K-1)$, by expanding $K-1$ in binary. At the singleton $r=1/K+O(1/S)$, so subtracting $r\log(1/r)$ and using $d\log 2<\log K+\log2$ gives the first line of \eqref{eq:entropy}. For the second line, $x_i=O(2^{-i})$ since the charged list has at most $\lceil K/2^i\rceil$ parts. For large $i$, each summand is bounded by $O(2^{-i}(i+1)^2)$, giving an absolute bound. We will use \eqref{eq:entropy} with $K$ of order $\log S$ or smaller.

\paragraph{A denominator for the induction.}
Call a real $z\ge16$ good if every positive integer $k$ with $|k-z/\gamma|\le(\log z)^3$ has $s_2(k)\ge\tfrac13\log_2 z$. The bad $z\in[2^j,2^{j+1}]$ lie within $O(j^3)$ of a point $\gamma k$, where $k=O(2^j)$ and $s_2(k)\le(j+1)/3$. Such integers number $O(2^{0.96j})$ by the binomial entropy bound for binary strings. Thus the integral of $(\log z)/z$ over all bad $z\ge16$ is finite. Consequently
\[
    H(L):=\int_{16}^L \mathbf{1}_{\{z\,\mathrm{good}\}}\frac{\log z}{z}\,dz
         =\tfrac12(\log L)^2+O(1).
\]
Let $\delta=1/64$. For large $L$, put $D(L)=L-\beta\log L+\delta H(L)$, where $\beta>0$ will be taken sufficiently large. Extend $D$ to a positive nondecreasing function with value $1$ on $L\le1$. This is possible because $D(L)\sim L$ and its derivative is positive for all sufficiently large $L$ where it exists.

For $S=a+b$, we prove by induction
\begin{equation}\label{eq:refined-induction}
   \log_2 F(2^a,2^b)\le \frac{\gamma S}{D(L)},\qquad L=\log(2+S)-B,
\end{equation}
where $B\ge0$ is a fixed shift chosen at the end. For all large $L$ take $K=\lceil D(L)/\gamma\rceil+1$. Since $S+2\ge e^L$, the integer rounding of parts incurs error at most $1/S$ in each part's fraction of $S$. With $D=D(L)$, we have
\begin{equation}\label{eq:refined-slack}
     Dr\ge \gamma-O(1/L),\qquad
     1/K\le \gamma/D-\Omega(1/L^2).
\end{equation}
Both implied constants can be taken independently of $B$ and $\beta$ for sufficiently large $L$, since $D\sim L$. The first bound uses $r\ge 1/K-1/S$. The second follows from $K\ge D/\gamma+1$.

Let $I$ be $1$ if $[L-\log(2K),L]$ contains a good real, and $0$ otherwise. For large $L$, every good $z$ in this interval satisfies
\[
  |K-1-z/\gamma|=O_{\beta}((\log L)^2)<(\log z)^3.
\]
Then $s_2(K-1)\ge\tfrac14\log_2 L$. By \eqref{eq:entropy}, using $1/K\ge\gamma/(2L)$ for large $L$, we obtain
\begin{equation}\label{eq:entropy-saved}
     E\le \gamma-I\frac{\gamma\log L}{8L}+o(1/L).
\end{equation}
The interval in the definition of $I$ contains all $L-\log(1/x_i)$, since each charged list has at least one part. On this interval the derivative of $D$ is bounded above almost everywhere by
\[
     v_L=1-\beta/L+2\delta I\,\log L/L.
\]
Indeed $\log z/z\le 2\log L/L$ there for large $L$, and the integral contributes zero if $I=0$.

Each charge uses a grid of logarithmic area $Sx_i$, with $\log(2+Sx_i)-B\ge L-\log(1/x_i)$. Apply the inductive bound to these grids. Write $d_i=\log(1/x_i)$ and $\Delta_i=D-D(L-d_i)$, so $0\le\Delta_i\le v_L d_i\le2d_i$. Since $d_i\le\log(2K)=o(D)$, the inequality
\[
  \frac{1}{D-\Delta_i}\le \frac1D+\frac{\Delta_i}{D^2}+\frac{2\Delta_i^2}{D^3}
\]
and the second estimate of \eqref{eq:entropy} give an absolute $C_1$ such that the total charge is bounded by
\begin{equation}\label{eq:refined-charge}
  Q\le \gamma S\sum_i\frac{x_i}{D(L-d_i)}
     \le \frac{\gamma S}{D^2}\left(D(1-r)+v_LE+\frac{C_1}{D}\right).
\end{equation}
For $E\ge\gamma/2$, \eqref{eq:entropy-saved} implies
\[
   v_LE\le \gamma-\frac{\beta\gamma}{2L}
     -I\gamma(1/8-2\delta)\frac{\log L}{L}+o(1/L).
\]
For smaller $E$ it stays below $\gamma$ by a constant margin. By \eqref{eq:refined-slack}, we can choose $\beta$ large enough that $Dr-v_LE-C_1/D\ge c_1/L$ for an absolute $c_1>0$. Then \eqref{eq:refined-charge} gives $Q\le\gamma S/D-\Omega(S/L^3)$. At a grid-size stop, the second term in the maximum in \eqref{eq:charges} satisfies $W=Sr\le S/K+1\le\gamma S/D-\Omega(S/L^2)$. The extra cost in \eqref{eq:charges} is $O((1+\log L)\log(2+S))=o(S/L^3)$, since the depth is at most $\lceil\log_2 K\rceil$. This proves the induction for $L\ge L_0$, with a threshold $L_0$ independent of $B$.

For $L\le1$, \eqref{eq:grid-base} gives $\log_2 F(2^a,2^b)\le S/2\le\gamma S$. For $1<L<L_0$, the coarse bound \eqref{eq:coarsebound} has denominator $\log(2+S)=L+B$. Taking $B$ large enough gives \eqref{eq:refined-induction} over this remaining range. With $B$ fixed, the expansion of $H$ yields
\[
   D(\log(2+S)-B)\ge\log(2+S)+c_0(\log\log(2+S))^2
\]
for some $c_0>0$ and all sufficiently large $S$. The $n\times n$ rank grid pads to $S=2\lceil\log_2 n\rceil$. Multiplying \eqref{eq:refined-induction} by $\log 2$ and decreasing $c_0$ if needed proves Theorem~\ref{thm:refinement}.


{\small
\begin{thebibliography}{9}
\setlength{\itemsep}{1pt}

\bibitem{Ajwani}
D.~Ajwani, K.~Elbassioni, S.~Govindarajan, and S.~Ray.
\newblock Conflict-free coloring for rectangle ranges using $O(n^{.382})$ colors.
\newblock \emph{Discrete Comput. Geom.}, 48(1):39--52, 2012.
\newblock \href{https://doi.org/10.1007/s00454-012-9425-5}{doi:10.1007/s00454-012-9425-5}.

\bibitem{Chan}
T.~M. Chan.
\newblock Conflict-free coloring of points with respect to rectangles and approximation algorithms for discrete independent set.
\newblock In \emph{Proc. 28th Annu. Sympos. Comput. Geom.}, pages 293--302, 2012.
\newblock \href{https://doi.org/10.1145/2261250.2261293}{doi:10.1145/2261250.2261293}.
\newblock \href{https://tmc.web.engr.illinois.edu/cfc_3_12.pdf}{Full version}.

\bibitem{ChenPachSzegedyTardos}
X.~Chen, J.~Pach, M.~Szegedy, and G.~Tardos.
\newblock Delaunay graphs of point sets in the plane with respect to axis-parallel rectangles.
\newblock \emph{Random Structures Algorithms}, 34(1):11--23, 2009.
\newblock \href{https://doi.org/10.1002/rsa.20246}{doi:10.1002/rsa.20246}.

\bibitem{Damasdi}
G.~Dam\'asdi.
\newblock Coloring questions on axis-parallel rectangles and arithmetic progressions.
\newblock \href{https://arxiv.org/abs/2602.18235}{arXiv:2602.18235}, 2026.

\bibitem{ErdosSzekeres}
P.~Erd\H{o}s and G.~Szekeres.
\newblock A combinatorial problem in geometry.
\newblock \emph{Compositio Math.}, 2:463--470, 1935.

\bibitem{EvenEtAl}
G.~Even, Z.~Lotker, D.~Ron, and S.~Smorodinsky.
\newblock Conflict-free colorings of simple geometric regions with applications to frequency assignment in cellular networks.
\newblock \emph{SIAM J. Comput.}, 33(1):94--136, 2003.
\newblock \href{https://doi.org/10.1137/S0097539702431840}{doi:10.1137/S0097539702431840}.

\bibitem{HarPeledSmorodinsky}
S.~Har-Peled and S.~Smorodinsky.
\newblock On conflict-free coloring of points and simple regions in the plane.
\newblock \emph{Discrete Comput. Geom.}, 34(1):47--70, 2005.
\newblock \href{https://doi.org/10.1007/s00454-005-1162-6}{doi:10.1007/s00454-005-1162-6}.

\bibitem{JinKwanLichev}
Z.~Jin, M.~Kwan, and L.~Lichev.
\newblock Colouring random Hasse diagrams and box-Delaunay graphs.
\newblock \href{https://arxiv.org/abs/2501.12373}{arXiv:2501.12373}, 2025.

\bibitem{KrizNesetril}
I.~K\v{r}\'{i}\v{z} and J.~Ne\v{s}et\v{r}il.
\newblock Chromatic number of Hasse diagrams, eyebrows and dimension.
\newblock \emph{Order}, 8(1):41--48, 1991.
\newblock \href{https://doi.org/10.1007/BF00385813}{doi:10.1007/BF00385813}.

\bibitem{Tomon}
I.~Tomon.
\newblock Box-Delaunay graphs of large chromatic number.
\newblock \href{https://arxiv.org/abs/2609.01439}{arXiv:2609.01439}, 2026.

\end{thebibliography}
}
\end{document}